\documentclass[reqno]{amsart}

\usepackage[T1]{fontenc}
\usepackage[utf8]{inputenc}
\usepackage{microtype}
\usepackage[vmargin=1in, hmargin=1.25in]{geometry}

\usepackage{mathtools}
\usepackage{mathrsfs}
	\usepackage{amssymb}
\allowdisplaybreaks[2]

\usepackage{enumitem}
\usepackage{booktabs}
\usepackage{longtable}
\usepackage{array}
\usepackage{tikz-cd}

\setlist[enumerate]{
  label=\textup{(\arabic*)},
  leftmargin=*,
  itemsep=3pt,
  topsep=4pt
}
\setlist[itemize]{
  leftmargin=*,
  itemsep=3pt,
  topsep=4pt
}

\usepackage[dvipsnames]{xcolor}
\usepackage[
  colorlinks=true,
  linkcolor=darkgray,
  citecolor=darkgray,
  urlcolor=darkgray,
  bookmarksnumbered=true,
  pdfdisplaydoctitle=true
]{hyperref}
\hypersetup{
  pdftitle={A real hyperbolic convex cocompact group with a free subgroup without Cannon-Thurston map and another free subgroup with proper conjugation},
  pdfauthor={Rupadarshi Ray},
  pdfsubject={Cannon-Thurston map of discrete free subgroups},
  pdfkeywords={Discrete free subgroup, Cannon-Thurston map, hyperbolic space}
}
\makeatletter
\def\@settitle{\begin{center}\normalfont\Huge
    \setlength{\baselineskip}{1.15em}\@title\par
  \end{center}}
\makeatother

\makeatletter
\renewcommand{\l@section}
  {\@tocline{1}{0pt}{0pt}{2.5em}{}}
\renewcommand{\l@subsection}
  {\@tocline{2}{0pt}{2em}{3.5em}{}}
\renewcommand{\l@subsubsection}
  {\@tocline{3}{0pt}{4em}{4.5em}{}}
\makeatother

\usepackage{thmtools}
\numberwithin{equation}{section}

\newtheorem{theorem}{Theorem}[section]
\newtheorem{proposition}[theorem]{Proposition}
\newtheorem{lemma}[theorem]{Lemma}
\newtheorem{corollary}[theorem]{Corollary}

\theoremstyle{definition}
\newtheorem{definition}[theorem]{Definition}
\newtheorem{example}[theorem]{Example}
\newtheorem{question}[theorem]{Question}

\theoremstyle{remark}
\newtheorem{remark}[theorem]{Remark}

\usepackage{tcolorbox}
\tcbuselibrary{breakable}

\tcbset{
  statementbox/.style={
    colback=white,
    colframe=black!35,
    boxrule=0.4pt,
    arc=0pt,
    left=8pt,
    right=8pt,
    top=5pt,
    bottom=5pt,
    before skip=10pt,
    after skip=10pt,
    before upper={\setlength{\parindent}{0pt}}
  }
}

\newcommand{\boxenvironment}[1]{\tcolorboxenvironment{#1}{statementbox}}

\boxenvironment{theorem}
\boxenvironment{proposition}
\boxenvironment{lemma}
\boxenvironment{corollary}
\boxenvironment{definition}
\boxenvironment{example}
\boxenvironment{question}
\boxenvironment{remark}
\boxenvironment{restatable}

\newcommand{\repeatboxed}[1]{\begin{tcolorbox}[statementbox]
    #1*\end{tcolorbox}}

\newcommand{\Z}{\mathbb{Z}}
\newcommand{\R}{\mathbb{R}}

\newcommand{\ip}[1]{\left\langle #1 \right\rangle}

\newcommand{\mor}[1]{\mathrm{#1}}
\newcommand{\cat}[1]{\mathsf{#1}}

\newcommand{\nit}[1]{\mathit{#1}}

\newcommand{\isom}{\cong}

\newcommand{\ra}[1]{\kern-1.5ex\xrightarrow{\ \ #1\ \ }\phantom{}\kern-1.5ex}
\newcommand{\ras}[1]{\kern-1.5ex\xrightarrow{\ \ \smash{#1}\ \ }\phantom{}\kern-1.5ex}

\DeclareMathAlphabet{\mathbfsf}{\encodingdefault}{\sfdefault}{bx}{n}

\RequirePackage{tikz-cd}
\RequirePackage{amssymb}
\usetikzlibrary{calc}
\usetikzlibrary{decorations.pathmorphing}
\usetikzlibrary{spath3}
\usetikzlibrary{nfold}

\tikzset{curve/.style={settings={#1},to path={(\tikztostart)
    .. controls ($(\tikztostart)!\pv{pos}!(\tikztotarget)!\pv{height}!270:(\tikztotarget)$)
    and ($(\tikztostart)!1-\pv{pos}!(\tikztotarget)!\pv{height}!270:(\tikztotarget)$)
    .. (\tikztotarget)\tikztonodes}},
    settings/.code={\tikzset{quiver/.cd,#1}
        \def\pv##1{\pgfkeysvalueof{/tikz/quiver/##1}}},
    quiver/.cd,pos/.initial=0.35,height/.initial=0}

\tikzset{between/.style n args={2}{/tikz/execute at end to={
    \tikzset{spath/split at keep middle={current}{#1}{#2}}
}}}

\tikzset{
tail reversed/.code={\pgfsetarrowsstart{tikzcd to}},
    2tail/.code={\pgfsetarrowsstart{Implies[reversed]}},
    2tail reversed/.code={\pgfsetarrowsstart{Implies}},
    coil/.code={\pgfsetarrowsstart{Glyph[glyph math command=looparrowleft]}},
    coil'/.code={\pgfsetarrowsstart{Glyph[glyph math command=looparrowleft, swap]}},
    multimap/.code={\pgfsetarrowsend{Glyph[glyph math command=multimap]}},
no body/.style={/tikz/dash pattern=on 0 off 1mm},
}

 \newcommand{\RH}{\R\pmb{H}}

\usepackage[
  backend=biber,
  style=authoryear,
  sorting=nyt,
  giveninits=true,
  uniquename=false,
  maxbibnames=99,
  maxcitenames=4,
  date=year,
  isbn=false,
  doi=true,
  eprint=true,
  url=true,
  backref=true,
  backrefstyle=none
]{biblatex}

\DeclareDelimFormat{nameyeardelim}{\addcomma\space}

\newcommand{\citebubble}[1]{\tcbox[
    on line,
    colback=black!3,
    colframe=black!30,
    boxrule=0.4pt,
    arc=3pt,
    boxsep=0pt,
    left=4pt,
    right=4pt,
    top=2pt,
    bottom=2pt
  ]{#1}}

\DeclareDelimFormat{nameyeardelim}{\addcomma\space}

\DeclareFieldFormat{bubblelink}{\DeclareFieldAlias{bibhyperref}{noformat}\bibhyperref{\citebubble{#1}}}

\DeclareCiteCommand{\cite}
  {\usebibmacro{prenote}}
  {\usebibmacro{citeindex}\printtext[bubblelink]{\printnames{labelname}\setunit{\addspace}\printtext[parens]{\printlabeldateextra}}}
  {\multicitedelim}
  {\usebibmacro{postnote}}

\AtEveryBibitem{\iffieldundef{doi}
    {\iffieldundef{eprint}
       {}
       {\clearfield{url}\clearfield{urldate}}}
    {\clearfield{url}\clearfield{urldate}}}

\usepackage{xpatch}

\makeatletter
\patchcmd\blx@bblinput{\blx@blxinit}
                      {\blx@blxinit
                      }{}{\fail}
\makeatother

\title{A real hyperbolic convex cocompact group with a free subgroup without Cannon-Thurston map and another free subgroup with proper conjugation}

\author[R. Ray]{Rupadarshi Ray}
\address{India}
\email{rupadarshiray@gmail.com}

\date{\today}

\subjclass[2020]{}

\usepackage[capitalise,noabbrev]{cleveref}
\crefname{question}{question}{questions}
\Crefname{question}{Question}{Questions}

\makeatletter
\newcommand*{\PaperRefTitle}[2]{\@namedef{paperref@title@#1}{#2}}
\newcommand*{\paperref@equation}{equation}

\newcommand*{\paperref@title}[1]{\@ifundefined{paperref@title@#1}{\protected@edef\paperref@name{\getrefbykeydefault{#1}{name}{}}\ifx\paperref@name\@empty\else\space(\nameref*{#1})\fi
  }{\space(\@nameuse{paperref@title@#1})}}

\DeclareRobustCommand{\PaperRef}[1]{\@ifundefined{r@#1@cref}{\PaperOriginalRef{#1}}{\begingroup
    \cref@gettype{#1}{\paperref@type}\ifx\paperref@type\paperref@equation
      \PaperOriginalRef{#1}\else
      \hyperref[#1]{\citebubble{\Cref*{#1}}}\fi
    \endgroup
  }}
\makeatother

\AddToHook{begindocument/end}{\NewCommandCopy{\PaperOriginalRef}{\ref}\RenewDocumentCommand{\ref}{s m}{\IfBooleanTF{#1}{\PaperOriginalRef*{#2}}{\PaperRef{#2}}}}

\begin{document}

\begin{abstract}
We start with a modified variant of the group constructed by Baker and Riley (2013) and show it is isomorphic to the fundamental group of an octagonal complex. By results of Desgroseilliers and Haglund (2013), this octagonal complex group admits a convex cocompact embedding into $\mor{Isom}(\RH^d)$. We then construct a discrete, finitely generated and free subgroup of the convex cocompact group whose orbit map does not admit a Cannon-Thurston map. Further, we construct another nonelementary finitely generated free subgroup $C$ of the convex cocompact group and an element $b$ such that $bCb^{-1}$ is a proper subgroup of $C$.
\end{abstract}

\maketitle
\pagestyle{plain}

\section{Introduction}\label{sec:introduction}

Consider the real hyperbolic space $\RH^d$ of dimension $d\ge 2$. Let $\mor{Isom}(\RH^d)$ denote the group of isometries of $\RH^d$. We have the classification of isometries into identity, elliptic-type (fixes a point in $\RH^{d}$), parabolic-type (fixes exactly one point in $\partial\RH^{d}$ and no point in the interior) and hyperbolic-type (fixes exactly two points in $\partial\RH^{d}$ and no point in the interior). A subgroup $G\leq \mor{Isom}(\RH^{d})$ is of \emph{purely hyperbolic-type} if each element of $G \setminus \left\{ \mathsf{Id} \right\}$ is of hyperbolic-type.

A discrete subgroup $G < \mor{Isom}(\RH^d)$ is called \emph{convex cocompact} if it acts cocompactly on the convex hull of its limit set $\Lambda(G)$ in $\partial\RH^d$, or equivalently any orbit map $G\to \RH^{d}$ is a quasiisometric embedding where $G$ is eqipped with the word metric. Convex cocompact subgroups are finitely generated, word Gromov hyperbolic and any orbit map $G\to \RH^{d}$ admits a Cannon-Thurston extension $\partial G  \to \partial\RH^{d}$.

In dimension 2, every finitely generated discrete subgroup of $\mor{Isom}(\RH^{2})$ is geometrically finite. That is, every finitely generated Fuchsian group of purely hyperbolic-type is convex cocompact. (\cite{1992katok_fuchsian}) 

In dimension 3 and above, however, there are finitely generated groups which are not geometrically finite. (\cite{1994ratcliffe_foundations}) There are multiple conjectures turned celebrated theorems on analytic, topological and geometric ``tameness'' of finitely generated Kleinian groups.

Finitely generated Kleinian groups of purely-hyperbolic type are abstractly isomorphic to a convex cocompact Kleinian group. This implies every purely hyperbolic-type finitely generated discrete subgroup of $\mor{Isom}(\RH^{3})$ is Gromov hyperbolic, and have a well-defined (abstract) Gromov boundary. Still, there is no reason to expect such groups to admit a Cannon-Thurston extension of their orbit map $\Gamma\to \RH^{d}$. Nevertheless,~\cite{2017mj_ctforkleinian} proved in a conclusion to a series of papers that Cannon-Thurston map does always exist for finitely generated Kleinian group of purely hyperbolic-type.

~\cite{1991kapovich_absence} constructed finitely generated discrete subgroups of $\mor{Isom}(\RH^{4})$ which are not finitely presentable and therefore are not Gromov hyperbolic. However, we may consider the purely hyperbolic-type discrete subgroups that are Gromov hyperbolic and ask if their orbit map admits a Cannon-Thurston extension.

We may try to search for such groups inside convex cocompact groups. Let $H$ be a finitely generated subgroup of a convex cocompact group $\Gamma$ and assume $H$ is Gromov hyperbolic. Then the orbit map $H\to \RH^{d}$ admits a Cannon-Thurston extension if and only if the inclusion $H \hookrightarrow \Gamma$ admits a Cannon-Thurston extension.

Therefore, the abstract problem of (non)existence of Cannon-Thurston map for Gromov hyperbolic groups may help us in constructing a subgroup of a convex cocompact group without a Cannon-Thurston extension.

~\cite{2013baker_cannonthurston} constructed a free subgroup of a Gromov hyperbolic group whose inclusion does not admit a Cannon-Thurston map. However, it is not known if this group admits a convex cocompact representation.

\begin{question}[Discrete groups without Cannon-Thurston maps, {\cite[Section 6.13]{2017mj_cannonthurston}}]\label{q:wct}
Let $S$ be a closed surface of genus greater than one and let $\Gamma= \pi_{1}(S)$ act freely properly discontinuously by isometries on $\RH^{d},d>3$ (or more generally a rank one symmetric space). Does a Cannon-Thurston map exist in general?

Can the small cancellation group of~\cite{2013baker_cannonthurston} act geometrically on a rank one symmetric space, thus giving a negative answer to above question with surface group replaced by free group?
\end{question}

\begin{question}[Oriented discrete subgroups with proper conjugation, {\cite[Question 1.2]{1998ohshika_selfembeddings}}]\label{q:ppc}
Let $G$ be a discrete finitely generated nonelementary subgroup of $\mor{Isom}^{+}(\RH^{d})$ for some integer $d\geq 4$. Then does the inclusion $\gamma G\gamma^{-1} \subseteq G$ for some $\gamma\in \mor{Isom}^{+}(\RH^{d})$ imply $\gamma G\gamma^{-1}=G$?
\end{question}

We also have a more general variant without the requirement that the isometries be orientation preserving.

\begin{question}[Discrete subgroups with proper conjugation, {\cite[Question 12.11 attributed to Potyagailo]{2007kapovich_kleinian}}]\label{q:kpc}
Let $G$ be a discrete finitely generated nonelementary subgroup of $\mor{Isom}(\RH^{d})$ for some integer $d\geq 4$. Then does the inclusion $\gamma G\gamma^{-1} \subseteq G$ for some $\gamma\in \mor{Isom}(\RH^{d})$ imply $\gamma G\gamma^{-1}=G$?
\end{question}

This holds for $d=3$ as proved in the same paper by~\cite{1998ohshika_selfembeddings}, when combined with the tameness conjecture turned theorem.

In this article, we start with a group $G$ modified from the group constructed by Baker and Riley. It is shown to be the fundamental group of an octagonal complex. Then we use the following theorem from~\cite{2013desgroseilliers_some} to embed it as a convex cocompact representation.

\begin{restatable}[Real hyperbolic convex cocompact embedding of evengonal complex groups, {\cite[Theorem 1.7]{2013desgroseilliers_some}}]{theorem}{BHthm}\label{BHthm}
Let $X$ be a simply connected $2m$-gonal complex with $m\geq 4$ and $\mu(X)\geq 4$. Let $\Gamma$ be a discrete cocompact subgroup of $\mor{Isom}(X)$. Then $\Gamma$ has a faithful convex cocompact representation $$ 
\rho: \Gamma \to \mor{Isom}(\RH^{d})$$ for some $d\geq 2$.
\end{restatable}

Then we construct a finitely generated, free subgroup $H$ of $G$ whose orbit map does not have a Cannon-Thurston extension. Further, another finitely generated free subgroup $C$ of $G$ is constructed along with an element $b\in G$ such that $bCb^{-1}$ is a proper subgroup of $C$.

\begin{restatable}[]{theorem}{mainresult}\label{thmmain}
There exists a convex cocompact subgroup $G< \mor{Isom}(\RH^{d})$ for some integer $d\geq 4$ which has the following properties.
\begin{itemize}
\item There is a finitely generated, free subgroup $H< G$ whose orbit map $H\to\RH^{d}$ does not admit a Cannon-Thurston extension.
\item There exists another finitely generated nonelementary free subgroup $C<G$ and an element $b\in G$ such that $b\in G$ such that $bCb^{-1}$ is a proper subgroup of $C$.
\item We have $H\cap C = \left\{ 1_{G} \right\}$ and $G$ is generated by $H$ and $C$.
\end{itemize}

\end{restatable}

\subsection*{Disclosure}
Generative tools were used during the preparation of this article to construct the positive words $C_{1},\dots, C_{r}, D_{1,1}, \dots, D_{r,s}$ which satisfies the required conditions, the proofs in the sections \ref{sub:covcom}, \ref{sub:bd}. After that a draft was written by the author, it was checked for errors using generative tools. It produced the contents of \ref{sub:propconj}. In the current draft, all mathematical statements, proofs, citations, and conclusions were written completely by the author, who takes full responsibility for the contents of the paper.

\tableofcontents

\section{Cell and polygonal complexes}

In this section we give the standard definitions in the theory of polygonal complexes and state the theorem by~\cite{2013desgroseilliers_some}.

\subsection{Graphs}
The graphs we are going to work with are undirected but with an ``artificially'' chosen ordering of the endpoints.

\begin{definition}
A \textbf{graph} is a tuple $G:=(V,E,\partial_{0},\partial_{1})$ consisting of two sets $V$ and $E$ whose elements are called \textbf{vertices} and \textbf{edges} respectively, with two maps $\partial_{0}, \partial_{1}:E\to V$ called the \textbf{ordered endpoint maps}.
We define the \textbf{endpoint map} as $$\begin{aligned}  \partial: E& \to \begin{pmatrix} V\\1 \end{pmatrix} \sqcup \begin{pmatrix} V\\ 2 \end{pmatrix}  \\ e& \mapsto \left\{ \partial_{0}(e), \partial_{1}(e) \right\} \end{aligned}$$
\end{definition}

This definition allows loops and parallel edges, which we require.

\begin{definition}
Let $G=(V,E)$ be a graph. An edge $e\in E$ is called a \textbf{loop} if $\left\vert \partial(e) \right\vert=1$. Two distinct edges $e_{1},e_{2}$ are \textbf{parallel} if $\partial(e_{1})=\partial(e_{2})$.
\end{definition}

We can consider cycles in a graph. Loops are cycles of length 1. A pair of parallel edges will produce a cycle of length 2. A triangle of edges is a cycle of length 3.

\begin{definition}
Let $G$ be a graph. The \textbf{girth} of $G$, $\mathrm{girth}(G)$ is $\infty$ if there are no cycles in $G$ and the minimum of lengths of all cycles in $G$ otherwise.
\end{definition}

The topological realization of a graph is a topological space obtained by gluing the unit interval $[0,1]$ to the vertices in place of every edge.
\begin{definition}
The topological realisation of a graph $G$ is the topological space
$$ \left\vert G \right\vert := \frac{V \sqcup  \left( \bigsqcup_{e\in E} [0,1] \right)  }{ \forall e\in E,\partial_{0}(e)\sim 0_{e}, \partial_{1}(e)\sim 1_{e}} $$ equipped with the quotient topology.
\end{definition}

Here, we are using the ``artificial'' ordering of the endpoints to simplify our definition.

\subsection{Cell complexes of dimension 2}
By attaching boundary of closed disks $\partial\overline{D^{2}}$ along some cycles of a graph $G$, we obtain a 2-complex.

\begin{definition}
Let $G=(V,E)$ be a graph and $\left\{ r_{\beta} \middle\vert \beta\in \mathscr{B} \right\}$ be a collection of continuous maps $r_{\beta}: S^{1} = \partial  \overline{D^{2}} \to \left\vert G \right\vert$ called \textbf{attaching maps}. The \textbf{2 dimensional cell complex} obtained by gluing closed disks along these attaching maps is the following topological space $$ X:= \frac{\left\vert G \right\vert \sqcup \bigsqcup_{\beta\in \mathscr{B}} \overline{D^{2}}}{\forall \beta\in \mathscr{B} \text{ and } x\in (\partial  \overline{D^{2}})_{\beta} , r_{\beta}(x) \sim x}  $$
equipped with the quotient topology.
The maps $\left\{ v \right\}\to X$ for $v\in V$ are the \textbf{0-cells}, the quotient maps $\iota_{e}:[0,1]_{e} \to X$ for $e\in E$ are the \textbf{1-cells} and the quotient maps $\iota_{\beta}: \overline{D^{2}}_{\beta}\to X$ for $\beta\in \mathscr{B}$ are the \textbf{2-cells}.

The collection of $k$-cells is denoted $\mathrm{cells}_{k}(X)$ for $k\in \left\{ 0,1,2 \right\}$.

The \textbf{0-skeleton} $X^{(0)} \subseteq X$ is the set of vertices, the 1-skeleton $X^{(1)}$ the union of images of all 1-cells, that is the image of $\left\vert G \right\vert$.

The \textbf{corners} of a 2-cell are the points in preimage of vertices in $X$, that is, for $s\in \mathrm{cells}_{2}(X)$, $$\mathrm{corners}(s):={s}^{-1}(X^{(0)}) \subseteq (\partial   \overline{D^{2}})_{s}$$ and the \textbf{sides} of this 2-cell are connected components of $\partial   \overline{D^{2}}_{s}\setminus \mathrm{corners}(s)$ $$ \mathrm{sides}(s) := \pi_{0}(\partial   \overline{D^{2}}_{s}\setminus \mathrm{corners}(s))$$
\end{definition}

The attaching maps could look ``horrible'' as they are only required to be continuous. However, we may homotope an attaching map to one that is ``edgewise linear''. The new 2-complex formed is homotopy equivalent to the old one. For our purposes the following definition is sufficient.

\begin{definition}
Let $X$ be a 2-dimensional cell complex. We call $X$ a \textbf{combinatorial $2$-complex} if, 
for every 2-cell $r$,
\begin{enumerate}
\item $\mathrm{corners}(r)$ is finite and nonempty
\item for each side of $r$, there exists an edge $e\in E$ such that $$r|_s:s\longrightarrow \iota_e((0,1))$$is a homeomorphism
\end{enumerate}
\end{definition}

Thus, each open side is attached homeomorphically to an open edge of $G$. However, different sides may be attached to the same edge, and different corners may be attached to the same vertex.

\subsection{Link of a vertex} The link of a vertex of a 2-complex is the ``tangent space'' at the point. It is actually a graph that carries information about the edges and 2-cells attached to the vertex. A loop at a vertex must account for two ``tangent directions''  in the link. This is organized in the following definition.

\begin{definition}
Let $K$ be a combinatorial 2-complex. The \textbf{link} of a 0-cell or vertex $v\in K$ is a graph $\mathrm{Lk}(v,K)$ whose
\begin{enumerate}
\item the set of vertices is $$ \left\{ (e,a)\in E\times \left\{ 0,1 \right\} \middle\vert \partial_{a} (e) = v \right\} $$ whose elements are called \textbf{germs} at $v$
\item the edges are the corners that are attached to $v$ and the endpoints $\partial (c)$ are the two germs that meet the 2-cell of $c$ in the corner $c$
\end{enumerate}
\end{definition}

Again, we are using the ordering of the endpoints.

\begin{example}
Consider the graph with one vertex $\left\{ A \right\}$ and one loop $e$.

\[\begin{tikzcd}
	A
	\arrow["e"{description}, no head, from=1-1, to=1-1, loop, in=55, out=125, distance=10mm]
\end{tikzcd}\]

The topological realisation is homeomorphic to the circle. By attaching a closed disk along the cycle $(e)$ we obtain a 2-complex homeomorphic to the closed disk.

There are two germs of $A$, $(e,0)$ and $(e,1)$, both of whose endpoints is $A$. We have attached one 2-cell, therefore the link of the unique vertex $A$ is the following graph.

\[\begin{tikzcd}
	{(e,0)} & {(e,1)}
	\arrow[no head, from=1-1, to=1-2]
\end{tikzcd}\]

\end{example}

\begin{example}
Consider the graph with two vertices $\left\{ A,B \right\}$ and two parallel edges $e_{1},e_{2}$. 

\[\begin{tikzcd}
	A && B
	\arrow["{e_2}"{description}, curve={height=12pt}, no head, from=1-1, to=1-3]
	\arrow["{e_1}"{description}, curve={height=-12pt}, no head, from=1-1, to=1-3]
\end{tikzcd}\]

The topological realisation is again homeomorphic to the circle.

By attaching a closed disk along the cycle $(e_{1},e_{2})$ we obtain a 2-complex, again homeomorphic to the 2-disk.

The link at $A$ is the following graph.

\[\begin{tikzcd}
	{e_1} && {e_2}
	\arrow[{description}, curve={height=-12pt}, no head, from=1-1, to=1-3]
\end{tikzcd}\]
\end{example}

\subsection{Covering of combinatorial 2-complexes}\label{sub:covcom}
In this section we prove that covering maps induces a graph isomorphism on the links.

\begin{definition}
Let $X$ be a combinatorial 2-complex and let
$p:\widetilde X\to X$ be a covering map. The
\textbf{lifted cell structure} on $\widetilde X$
is defined as follows.
\begin{enumerate}
\item The vertices of $\widetilde X$ are the points
of $p^{-1}(V)$.

\item For each edge $e\in E$, the connected components
of $$p^{-1}\bigl(\iota_e((0,1))\bigr)$$ are the open edges of $\widetilde X$. Their characteristic maps are the lifts

$$\widetilde\iota_e:[0,1]\to\widetilde X$$

of $\iota_e$. The ordered endpoints of a lifted edge
are $\widetilde\iota_e(0)$ and
$\widetilde\iota_e(1)$.

\item For each $\beta\in\mathscr B$, the connected
components of $$p^{-1}\bigl(\iota_\beta(D^2_\beta)\bigr)$$

are the open $2$-cells of $\widetilde X$, where
$D^2_\beta$ denotes the interior of the characteristic
disk $\overline{D^2}_\beta$. Their characteristic maps
are the lifts
\[
\widetilde\iota_\beta:
\overline{D^2}_\beta\to\widetilde X
\]
of $\iota_\beta$. The corresponding attaching maps are
\[
\widetilde r_\beta
:=
\widetilde\iota_\beta
\big|_{\partial\overline{D^2}_\beta}.
\]
Here different lifts of the same characteristic map
give different lifted cells.
\end{enumerate}
\end{definition}

Each open cell of $\widetilde X$ is mapped
homeomorphically onto the corresponding open cell
of $X$.

The existence and uniqueness of these lifts, after
prescribing the image of one point, follow from~\cite[Propositions~1.33--1.34]{2002hatcher_algebraic}, since
$[0,1]$ and $\overline{D^2}$ are simply connected.

The lifted cell structure makes $\widetilde X$ a
combinatorial $2$-complex. Indeed, writing
$\widetilde V=p^{-1}(V)$, we have $$\widetilde r_\beta^{-1}(\widetilde V) = r_\beta^{-1}(V)$$
Thus, each lifted disk has the same finite, nonempty
set of corners in its boundary as the original disk.
Moreover, the restriction of $\widetilde r_\beta$
to each open side is a homeomorphism onto an open
lifted edge.

\begin{lemma}
Let $X$ be a connected combinatorial $2$-complex and
let $p:\widetilde X\to X$ be its universal covering,
equipped with the lifted cell structure. For every
vertex $\tilde v\in\widetilde X$, the map $p$ induces
an isomorphism of graphs
\[
p_{\tilde v}:
\mathrm{Lk}(\tilde v,\widetilde X)
\longrightarrow
\mathrm{Lk}(p(\tilde v),X).
\]
\end{lemma}

\begin{proof}
Write $v=p(\tilde v)$. We show that the germs and
corners at $v$ lift uniquely to germs and corners
at $\tilde v$, and that this correspondence
preserves endpoints.

Let $(e,a)$ be a germ at $v$, where $a\in\{0,1\}$.
Then $\iota_e(a)=v$. There is a unique lift
\[
\widetilde\iota_e:[0,1]\to\widetilde X
\]
such that
\[
p\circ\widetilde\iota_e=\iota_e,
\qquad
\widetilde\iota_e(a)=\tilde v.
\]
It determines a lifted edge $\tilde e$ and a germ
$(\tilde e,a)$ at $\tilde v$. Conversely, every germ
at $\tilde v$ arises in this way. Therefore, $p$
induces a bijection between the vertices of the
two link graphs.

Now let $c\in r_\beta^{-1}(v)$ be a corner of the
disk $\overline{D^2}_\beta$. Since this disk is
simply connected, there is a unique lift
\[
\widetilde\iota_\beta:
\overline{D^2}_\beta\to\widetilde X
\]
such that
\[
p\circ\widetilde\iota_\beta=\iota_\beta,
\qquad
\widetilde\iota_\beta(c)=\tilde v.
\]
Thus $c$ determines a unique corner of a lifted
$2$-cell at $\tilde v$. Conversely, every corner
at $\tilde v$ arises in this way. Therefore, $p$
induces a bijection between the edges of the
two link graphs. We count each corner separately
in its characteristic disk, even if several
corners are attached to the same vertex.

Finally, let $(e,a)$ and $(f,b)$ be the two germs
determined by the sides meeting at $c$. Restricting
$\widetilde\iota_\beta$ to these sides gives their
lifts through $\tilde v$. By uniqueness of lifts,
the germs determined by the lifted corner are
exactly the lifts of $(e,a)$ and $(f,b)$ constructed
above. Hence, the bijections preserve endpoints,
and $p_{\tilde v}$ is a graph isomorphism.
\end{proof}

\begin{remark}
The same proof applies to every covering equipped
with the lifted cell structure. Consequently,
$$\mathrm{girth}\bigl(\mathrm{Lk}(\tilde v,\widetilde X)\bigr)
=
\mathrm{girth}\bigl(\mathrm{Lk}(p(\tilde v),X)\bigr).
$$
\end{remark}

\subsection{Presentation 2-complex of a group} We may use the Van Kampen theorem to describe the fundamental group of a 2-complex. Any group can be obtained in such a way as shown by the presentation 2-complex of a group.

\begin{definition}[{\cite[Section 1.3]{2002hatcher_algebraic}}]
Let $G$ be a group presented by $$ G \isom_{\cat{Grp}} \ip{ g_{\alpha}, \alpha\in \mathscr{A} \middle\vert r_{\beta} , \beta\in \mathscr{B} }  $$
Each relation $r_{\beta}$ represents a word in the letters $\left\{ g_{\alpha} \middle\vert \alpha\in \mathscr{A} \right\}$. Then the 2-dimensional cell complex $X_{G}$ obtained by attaching closed disks along the cycles given by the relations, that is, $$X_{G}:= \frac{\bigwedge_{\alpha\in \mathscr{A}} S^{1} \sqcup \left(  \coprod_{\beta\in \mathscr{B}} \overline{D^{2}} \right) }{\forall \beta \in \mathscr{B},(\partial  \overline{D^{2}})_{\beta} \sim r_{\beta}} $$
is called the \textbf{presentation 2-complex} of the group $G$.
\end{definition}

By the van Kampen theorem, we know $\pi_{1}(X_{G}, v) \cong G$.

\begin{example}
There are no relations in the standard presentation of the free group $F_{g}:= \left\langle x_{1},\dots,x_{g} \right\rangle$, thus its presentation 2-complex is simply the wedge sum of $g$ many circles $\bigwedge_{1\leq k\leq g}S^{1}$.
\[\begin{tikzcd}
	\bullet
	\arrow["{x_1}", from=1-1, to=1-1, loop, in=55, out=125, distance=10mm]
	\arrow["\dots", from=1-1, to=1-1, loop, in=145, out=215, distance=10mm]
	\arrow["{x_g}", from=1-1, to=1-1, loop, in=235, out=305, distance=10mm]
	\arrow["{x_2}", from=1-1, to=1-1, loop, in=100, out=170, distance=10mm]
	\arrow["{x_{g-1}}", from=1-1, to=1-1, loop, in=190, out=260, distance=10mm]
\end{tikzcd}\]

\end{example}

\begin{example}
For the presentation $$ \left\langle x\middle\vert x \right\rangle  $$ the presentation 2-complex is homeomorphic to the closed 2-disk $\overline{D^{2}}$.
\end{example}

\begin{example}For the presentation $$ \left\langle x\middle\vert x^{2} \right\rangle  $$ the presentation 2-complex is homeomorphic to the non-orientable 2-manifold $\R \pmb{P}^{2}$.
\end{example}

\begin{example}
For the presentation $$ \left\langle x\middle\vert x^{3} \right\rangle  $$ the presentation 2-complex is not a 2-manifold.

The attaching diagram is as follows.
\[\begin{tikzcd}[column sep=large]
	&&& {} & \bullet & \\
	{} &&& \bullet && \bullet \\
	\bullet
	\arrow["\sim"{description}, curve={height=18pt}, Rightarrow, nfold, squiggly, from=1-4, to=2-1]
	\arrow["x"{description}, tail reversed, no head, from=1-5, to=2-6]
	\arrow["x"{description}, tail reversed, no head, from=2-4, to=1-5]
	\arrow["x"{description}, tail reversed, no head, from=2-6, to=2-4]
	\arrow["x"{description}, tail reversed, no head, from=3-1, to=3-1, loop, in=55, out=125, distance=10mm]
\end{tikzcd}\]

The single vertex of the presentation 2-complex has 2 germs and 3 corners attached to it. The link is the following graph.

\[\begin{tikzcd}
	{(x,0)} & {(x,1)}
	\arrow[no head, from=1-1, to=1-2]
	\arrow[shift left=3, no head, from=1-1, to=1-2]
	\arrow[shift right=3, no head, from=1-1, to=1-2]
\end{tikzcd}\]

We observe the link has no loops, but has parallel edges.
\end{example}

\subsection{Polygonal complexes}
Every graph $G=(V,E)$ has a natural metric obtained by assigning each edge with length 1 and putting the length metric on the set of vertices $V$. The same construction gives a metric on $\left\vert G \right\vert$.

\begin{definition}[{\cite[Section 1.1]{2013desgroseilliers_some}}]\label{def:polygonal}

A \textbf{polygonal complex} is a 2-dimensional cell complex $X$ such that

\begin{enumerate}
\item the 1-skeleton $X^{(1)}$ is a metric graph where each edge has length 1
\item each 2-cell $s: \overline{D^{2}}\to X$, $\overline{D^{2}}$ is equipped with a metric isometric to a regular convex (closed) polygon in $\R^{2}$ and each 2-cell is thus called a \textbf{polygon} of $X$ and denoted by $s:P\to X$
\item the attaching map of a polygon $P$ is a local isometry $s\vert_{\partial P}:\partial P \to X^{(1)}$
\item the link of a 0-cell, which is a graph, has no loops and no parallel edges
\end{enumerate}
\end{definition}

Every polygon in $\R^{2}$ of course has at least 3 sides. Therefore, by (2) there are at least 3 sides to the 2-cells. By (3) the attaching maps $r_{\beta}: \partial P\to X^{(1)}$ are locally injective. If $e$ is a loop, and $r_{\beta}$ attaches $\partial P$ along $e$, then $r_{\beta}$ has only two corners. Therefore, by (2) and (3) we conclude there are no disks attached over a loop in $G$ transversing it only once or twice. This eliminates presentations of the form $\left\langle x\middle\vert x \right\rangle$ and $\left\langle x\middle\vert x^{2} \right\rangle$. However, the presentation $\left\langle x\middle\vert x^{3} \right\rangle$ is allowed, as the attaching map transverses the loop three times.

\begin{definition}
A polygonal complex is \textbf{$k$-gonal} if each polygon has $k$ edges and \textbf{even-gonal} if each polygon has an even number of edges.

We define $$ \mu(X):= \min \left\{ \mathrm{girth}(\mathrm{Lk}(v)) \middle\vert v\in X^{(0)} \right\} $$
\end{definition}

By (4) we have $\mu(X)\geq 3$.

\begin{example}\label{eg:square}
Consider the presentation of $\Z^{2}$ with the generators $(1,0)$ and $(0,1)$ given by $$ \left\langle x,y\middle\vert xyx^{-1}y^{-1} \right\rangle  $$
The attaching diagram is as follows.
\[\begin{tikzcd}
	&&& \bullet && \bullet \\
	&&& {} \\
	{} &&& \bullet && \bullet \\
	\bullet
	\arrow["x"{description}, from=1-4, to=3-4]
	\arrow["{y^{-1}}"{description}, from=1-6, to=1-4]
	\arrow["\sim"{description}, curve={height=18pt}, Rightarrow, nfold, squiggly, from=2-4, to=3-1]
	\arrow["y"{description}, from=3-4, to=3-6]
	\arrow["{x^{-1}}"{description}, from=3-6, to=1-6]
	\arrow["x"{description}, tail reversed, no head, from=4-1, to=4-1, loop, in=55, out=125, distance=10mm]
	\arrow["y"{description}, tail reversed, no head, from=4-1, to=4-1, loop, in=235, out=305, distance=10mm]
\end{tikzcd}\]

There are four germs at the unique vertex and the link is as follows.

\[\begin{tikzcd}[row sep=small]
	{(x,0)} & {(y,1)} \\
	{(x,1)} & {(y,0)}
	\arrow[no head, from=1-1, to=1-2]
	\arrow[no head, from=1-1, to=2-2]
	\arrow[no head, from=1-2, to=2-1]
	\arrow[no head, from=2-1, to=2-2]
\end{tikzcd}\]

We observe the link has no loops, parallel edges or triangles.
\end{example}

Finally, we have the following embedding theorem.

\repeatboxed{\BHthm}

We observe that rectangular and hexagonal complex do not satisfy the hypothesis since every polygon must have at least eight sides. Thus, at the very least, we must consider octagonal complexes. 

As remarked before, by definition a polygonal complex has $\mu\geq 3$ as the links must not have loops or parallel lines. Now we must exclude ones with $\mu=3$, that is, ones that has a vertex link with a triangle.

\begin{example}
We may try to subdivide the presentation complex in~\ref{eg:square}, for instance, in the following way. For each pair of opposites side of the square we add a new vertex, say $A$ and $B$.

The attaching diagram is as follows.

\[\begin{tikzcd}
	&&&&&& B && \\
	&&&&& \bullet && \bullet \\
	&&&& A &&&& A \\
	& \bullet &&&& \bullet && \bullet \\
	A && B &&&& B
	\arrow["{b^{-1}_1}", from=1-7, to=2-6]
	\arrow["{a_{1}}"{description}, from=2-6, to=3-5]
	\arrow[curve={height=30pt}, Rightarrow, nfold, squiggly, from=2-6, to=4-2]
	\arrow["{b_2^{-1}}", from=2-8, to=1-7]
	\arrow["{a_{2}}", from=3-5, to=4-6]
	\arrow["{a_1^{-1}}", from=3-9, to=2-8]
	\arrow["{a_1}", from=4-2, to=5-1]
	\arrow["{b_1}", from=4-2, to=5-3]
	\arrow["{b_1}", from=4-6, to=5-7]
	\arrow["{a_2^{-1}}", from=4-8, to=3-9]
	\arrow["{a_2}", shift left=3, from=5-1, to=4-2]
	\arrow["{b_2}", shift left=3, from=5-3, to=4-2]
	\arrow["{b_2}", from=5-7, to=4-8]
\end{tikzcd}\]

The new 2-complex is homeomorphic to the old one, as we have simply added more vertices and edges, we did not change how the disks are glued.

However, consider the new vertex $A$. It has two germs and is attached to two corners. The link at $A$ is the following graph.

\[\begin{tikzcd}
	{(a_1,1)} \\
	{(a_2,0)}
	\arrow[curve={height=6pt}, no head, from=1-1, to=2-1]
	\arrow[curve={height=-6pt}, no head, from=1-1, to=2-1]
\end{tikzcd}\]
The link does not have loops but it has parallel edges.
\end{example}

Of course, we know $\Z^{2}$, or even $\Z^{n}, n\geq 2$ cannot be embedded as a convex cocompact group in $\mor{Isom}(\RH^{d})$ as these groups are not Gromov hyperbolic.

\section{Octagonal complex group}\label{sec:octagonalcomplexgroup}

\subsection{The group}\label{sub:thegroup}

In this section we describe properties of the group that is our candidate for the counterexample.

Let $$ G:= \left\langle \begin{aligned} b, c_{1},\dots,c_{r}\\ d_{1},\dots,d_{s} \end{aligned} \middle\vert \begin{aligned} \forall 0<k\leq r ,&\   bc_{k}b^{-1} = C_{k} \\ \forall 0<k\leq  r, 0< j\leq s,&\    c_{k}d_{j}c_{k}^{-1} = D_{j,k}  \end{aligned}  \right\rangle  $$ where $C_{k}\in \left\langle c_{1},\dots,c_{r}  \right\rangle$ and $D_{j,k}\in \left\langle d_{1},\dots,d_{s} \right\rangle$ are positive words of length $l$ each.

We set $$ \begin{aligned}  r &=28\\ s&=(28)^{2} \\ l &=28+1 =29 \end{aligned} $$
Hence, there are $$ 1+r+s = 1+28 + (28)^{2} $$ generators and $$ r+rs = 28+(28)^{3} $$ relations in the above presentation of the group $G$.

On the letters $\left\{ x_{1},\dots,x_{q} \right\}$ consider the words $$ \begin{aligned} x_{1}x_{1}x_{2}x_{1}x_{3}x_{1}\dots x_{1}x_{q}\\ x_{2}x_{2}x_{3}x_{2}x_{4}\dots x_{2}x_{q}\\ \dots\\x_{q-1}x_{q-1} x_{q} \\x_{1} \end{aligned} $$
We wish to use the product of all these words.

\begin{lemma}
The positive word $$T(x_{1},\dots,x_{q}):= \left( \prod_{i=1}^{q} x_{i} \left(  \prod_{j=i+1}^{q} (x_{i}x_{j}) \right) \right) x_{1}$$ has length $q^{2}+1$ and have no adjacent ordered pair $(x_{a}x_{b})$ occurring twice where $1\leq a,b\leq q$.
\end{lemma}

\begin{proof}
For $1\leq j\leq q$ the $j$-th row has length $$ 1+ 2(q-j) $$ Therefore, $T$ has length $$\begin{aligned} &\ \sum_{j=1}^{q} (1+2(q-j)) +1 \\ =&\ q+ 2 \sum_{j=1}^{q} (q-j) +1\\ = &\ q+ q(q-1)+1\\ = &\ q^{2}+1 \end{aligned}$$
Thus, $T$ has exactly $q^{2}$ adjacent pairs $(x_{a},x_{b})$ where $a,b\in \left\{ 1,\dots,q \right\}$. We show that each of the $q^{2}$ ordered pairs occurs at least once.

\begin{itemize}
\item Suppose first $a<q$. If $a=b$ then $x_{a}x_{a}$ is the first adjacent pair in the $a$-th row. 
\item If $b>a$, then the subword $x_{a}x_{b}$ occurs in the $a$-th row. 
\item If $b<a$, then the $b$-th row contains the subword $x_{b}x_{a}x_{b}$ and hence contains the adjacent pair $x_{a}x_{b}$
\item If $a=q$, the pair $x_{q}x_{1}$ occurs between the last row and the final letter $x_{1}$.
\item If $a=q$ and $b\in \left\{ 2,\dots ,q \right\}$, then the $b-1$-st row ends in $x_{q}$ and the $b$-th row begins with $x_{b}$. Therefore the pair $x_{q}x_{b}$ occurs between these two rows.
\end{itemize}

Thus, every ordered pair occurs at least once. Since there are $q^{2}$ ordered pairs and exactly $q^{2}$ adjacent positions in $T$, every ordered pair occurs exactly once.
\end{proof}

Assuming $28$ divides $q^{2}$ and write $$ T(x_{1},..,x_{q}) = v_{0}v_{1}\dots v_{q^{2}} $$We partition the $q^{2}$ adjacent-pair positions into successive blocks of 28. The corresponding overlapping subwords are $$ V_{k}(x_{1},\dots ,x_{q}):= v_{28k}v_{28k+1} \dots v_{28k+28} $$ for $0\leq k < q^{2}/28$. Each word $V_{k}$ is of length $29$ and two consecutive subwords $V_{k}$ and $V_{k+1}$ have one common endpoint letter.

We now choose the words $C_{k}$ and $D_{j,k}$ for the group $G$ as the following. Since $r=28, s=(28)^2$, 28 divides both $r$ and $s$. Let
\begin{align}  C_{k} &:= V_{k-1}(c_{1},\dots,c_{r})  \tag*{for $0< k \leq r$} \\ \text{and }D_{j,k}&:= V_{\varphi(j,k)}(d_{1},\dots,d_{s}) \tag*{ for $0< k \leq r, 0< j \leq s$}\end{align}
where $\varphi$ is any bijection $$ \varphi: \{1,\dots,s\} \times \{1,\dots,r\} \to \{0,\dots,s^{2}/28-1\}	 $$ which is well-defined because $s^{2}/28 = (28)^{4}/28 = (28)^{3} = rs$.

\begin{lemma}
The homomorphism $$\begin{aligned}  \phi: \left\langle c_{1},..,c_{r} \right\rangle& \to \left\langle c_{1},\dots,c_{r} \right\rangle    \\  c_{k} &\mapsto C_{k}  \end{aligned}$$ is injective. For each $k$, the homomorphism $$\begin{aligned}  \psi_{k}: \left\langle d_{1},\dots,d_{s} \right\rangle &\to \left\langle d_{1},\dots,d_{s} \right\rangle    \\ d_{j}& \mapsto D_{j,k} \end{aligned}$$ is injective.
\end{lemma}

\begin{proof}
We prove that $\phi$ is injective. Since no adjacent
ordered pair occurs twice in the family
$C_1,\dots,C_r$, two words with distinct indices
have neither a common prefix nor a common suffix
of length $2$.

Let
$$
w=c_{i_1}^{\varepsilon_1}\dots c_{i_m}^{\varepsilon_m},
\qquad \varepsilon_j\in\{1,-1\},
$$
be a nonempty freely reduced word. Then
$$
\phi(w)=C_{i_1}^{\varepsilon_1}\dots
C_{i_m}^{\varepsilon_m}.
$$
If $\varepsilon_j=\varepsilon_{j+1}$, there is no cancellation in $C_{i_{j}}^{\epsilon_{j}}C_{i_{j+1}}^{\epsilon_{j+1}}$, as all $C_i$ are positive words.
If $\varepsilon_j=-\varepsilon_{j+1}$, then $i_j\neq i_{j+1}$ because $w$ is freely reduced.
Cancellation in $C_{i_{j}}^{\epsilon_{j}}C_{i_{j+1}}^{\epsilon_{j+1}}$ is therefore determined by a common prefix or suffix of two distinct words. That is, for the case $\epsilon_{j}=1, \epsilon_{j+1}=-1$, we have $$\begin{aligned}  C_{i_{j}} & = \dots x_{b} x_{a}\\ C_{i_{j+1}} & = \dots x_{c} x_{a} \\ \text{ and } (C_{i_{j}}^{\epsilon_{j}})(C_{i_{j+1}}^{\epsilon_{j+1}}) &= (\dots x_{b}x_{a}) (x_{a}^{-1}x_{c}^{-1}\dots)    \end{aligned}$$ But because of ordered pair uniqueness, $c\neq b$. So there is at most one letter reduced from each $C_{i_{\alpha}}^{\epsilon_{\alpha}}$. Similarly, this holds for $\epsilon_{j}=-1, \epsilon_{j+1}=1$.

We prove by induction on $n$ that the freely reduced product $$ C_{i_{1}} ^{\epsilon_{1}} \dots C_{i_{n}}^{\epsilon_{n}}$$ ends with a subword of $C_{i_{n}}^{\epsilon_{n}}$ of length at least 28.

\begin{itemize}
\item \textbf{Base case:} For $n=1$, the reduced product is $C_{i_{1}}^{\epsilon_{1}}$ itself which has length 29. Thus the assertion holds.
\item \textbf{Induction hypothesis}. We assume the assertion holds for some $n\in \left\{ 2,\dots, m \right\}$. Thus, the freely reduced product $$ C_{i_{1}} ^{\epsilon_{1}} \dots C_{i_{n}}^{\epsilon_{n}}$$ ends with a subword of $C_{i_{n}}^{\epsilon_{n}}$ of length at least 28.
\item \textbf{Induction step:} We append $C_{i_{n}+1}^{\epsilon _{n+1}}$ and obtain $$ ( C_{i_{1}} ^{\epsilon_{1}} \dots C_{i_{n}}^{\epsilon_{n}})(C_{i_{n+1}}^{\epsilon _{n+1}}) $$ If $\epsilon_{n}= \epsilon_{n+1}$  then no cancellation occurs and the new product ends with all 29 letters of the last factor. If $\epsilon_{n}= -\epsilon_{n+1}$, then $i_{n}\neq i_{n+1}$ and the previous argument shows that at most one letter is cancelled from each of the last two factors. Thus, the new product ends with a subword of $C_{i_{n}+1}^{\epsilon _{n+1}}$ of length at least 28.
\end{itemize}

Thus free reduction removes at most two letters
at each of the $m-1$ junctions, giving
$$
|\phi(w)|_{\{c_1,\dots,c_r\}}
\geq 29m-2(m-1)
=27m+2>0.
$$
Hence $\phi(w)\neq 1$, and $\phi$ is injective.

For each fixed $k$, the words
$D_{1k},\dots,D_{sk}$ satisfy the same length and
ordered-pair conditions. The same argument proves
that $\psi_k$ is injective.
\end{proof}

\subsection{The octagonal complex}

For the group $G$ constructed in~\ref{sub:thegroup}, each relation is of the form $$R= tzt^{-1}W^{-1} , \ \  W=w_{1}\dots w_{29}$$ 
Therefore, each polygon of the presentation complex of $G$ has $3+29 = 32$ sides, which is glued into the bouquet of circles determined by the generators of $G$. The attaching diagram for the relations is as follows.

\[\begin{tikzcd}[column sep=2.7em,row sep=4em]
	\bullet & \bullet & \bullet & \bullet & \bullet & \bullet & \bullet & \bullet & \bullet & \bullet \\
	\bullet & \bullet & \bullet & \bullet & \bullet & \bullet & \bullet & \bullet & \bullet & \bullet \\
	& \bullet & \bullet & \bullet &&& \bullet & \bullet & \bullet \\
	&& \bullet & \bullet & \bullet & \bullet & \bullet & \bullet \\
	\\
	\\
	&&&& \bullet
	\arrow["{w^{-1}_{4}}"{description}, from=1-1, to=2-1]
	\arrow["{w^{-1}_{5}}"{description}, from=1-2, to=1-1]
	\arrow["{w^{-1}_{9}}"{description}, from=1-3, to=2-3]
	\arrow["{w^{-1}_{10}}"{description}, from=1-4, to=1-3]
	\arrow["{w^{-1}_{14}}"{description}, from=1-5, to=2-5]
	\arrow["{w^{-1}_{15}}"{description}, from=1-6, to=1-5]
	\arrow["{w^{-1}_{19}}"{description}, from=1-7, to=2-7]
	\arrow["{w^{-1}_{20}}"{description}, from=1-8, to=1-7]
	\arrow["{w^{-1}_{24}}"{description}, from=1-9, to=2-9]
	\arrow["{w^{-1}_{25}}"{description}, from=1-10, to=1-9]
	\arrow["{w^{-1}_{3}}"{description}, from=2-1, to=3-2]
	\arrow["{w^{-1}_{6}}"{description}, from=2-2, to=1-2]
	\arrow["{w^{-1}_{8}}"{description}, from=2-3, to=3-3]
	\arrow["{w^{-1}_{11}}"{description}, from=2-4, to=1-4]
	\arrow["{w^{-1}_{13}}"{description}, from=2-5, to=3-4]
	\arrow["{w^{-1}_{16}}"{description}, from=2-6, to=1-6]
	\arrow["{w^{-1}_{18}}"{description}, from=2-7, to=3-7]
	\arrow["{w^{-1}_{21}}"{description}, from=2-8, to=1-8]
	\arrow["{w^{-1}_{23}}"{description}, from=2-9, to=3-8]
	\arrow["{w^{-1}_{26}}"{description}, from=2-10, to=1-10]
	\arrow["{w^{-1}_{2}}"{description}, from=3-2, to=4-3]
	\arrow["{w^{-1}_{7}}"{description}, from=3-3, to=2-2]
	\arrow["{w^{-1}_{12}}"{description}, from=3-4, to=2-4]
	\arrow["{w^{-1}_{17}}"{description}, from=3-7, to=2-6]
	\arrow["{w^{-1}_{22}}"{description}, from=3-8, to=2-8]
	\arrow["{w^{-1}_{27}}"{description}, from=3-9, to=2-10]
	\arrow["{w^{-1}_{1}}"{description}, from=4-3, to=4-4]
	\arrow["t"{description}, from=4-4, to=4-5]
	\arrow["z"{description}, from=4-5, to=4-6]
	\arrow[curve={height=12pt}, between={0.2}{0.8}, Rightarrow, nfold, squiggly, from=4-5, to=7-5]
	\arrow["{t^{-1}}"{description}, from=4-6, to=4-7]
	\arrow["{w^{-1}_{29}}"{description}, from=4-7, to=4-8]
	\arrow["{w^{-1}_{28}}"{description}, from=4-8, to=3-9]
	\arrow["t", from=7-5, to=7-5, loop, in=55, out=125, distance=10mm]
	\arrow["{w_1}", from=7-5, to=7-5, loop, in=100, out=170, distance=10mm]
	\arrow["{w_{29}}", from=7-5, to=7-5, loop, in=190, out=260, distance=10mm]
	\arrow["\dots", from=7-5, to=7-5, loop, in=145, out=215, distance=10mm]
	\arrow["z", from=7-5, to=7-5, loop, in=235, out=305, distance=10mm]
\end{tikzcd}\]

For each relation $R$, we introduce 4 new edges $a_{R,1},\dots,a_{R,4}$ and we subdivide each such 32-gon into five octagons with the following boundary words (suppressing the $R$ for the relation).

$$
\begin{aligned}
&a_1w_7^{-1}\cdots w_1^{-1},\\
&t\,a_2w_{12}^{-1}\cdots w_8^{-1}a_1^{-1},\\
&z\,a_3w_{17}^{-1}\cdots w_{13}^{-1}a_2^{-1},\\
&t^{-1}a_4w_{22}^{-1}\cdots w_{18}^{-1}a_3^{-1},\\
&w_{29}^{-1}\cdots w_{23}^{-1}a_4^{-1}.
\end{aligned}
$$

Let $K$ denote the resulting 2-complex. This operation only subdivides each original 2-cell by four diagonal edges. Hence $K$ is homeomorphic to the presentation 2-complex of $G$ and therefore $$ \pi_{1}(K, v)  \isom G$$
Each displayed boundary word has length eight and has no immediate cancellation including between its last and first letters. Thus after each face is given metric of a regular octagon in $\R^{2}$, every attaching map is a local isometry. The attaching diagram for $K$ is as follows.

\[\begin{tikzcd}[column sep=2.7em,row sep=4em]
	\bullet & \bullet & \bullet & \bullet & \bullet & \bullet & \bullet & \bullet & \bullet & \bullet \\
	\bullet & \bullet & \bullet & \bullet & \bullet & \bullet & \bullet & \bullet & \bullet & \bullet \\
	& \bullet & \bullet & \bullet &&& \bullet & \bullet & \bullet \\
	&& \bullet & \bullet & \bullet & \bullet & \bullet & \bullet \\
	\\
	\\
	&&&& \bullet
	\arrow["{w^{-1}_{4}}"{description}, from=1-1, to=2-1]
	\arrow["{w^{-1}_{5}}"{description}, from=1-2, to=1-1]
	\arrow["{w^{-1}_{9}}"{description}, from=1-3, to=2-3]
	\arrow["{w^{-1}_{10}}"{description}, from=1-4, to=1-3]
	\arrow["{w^{-1}_{14}}"{description}, from=1-5, to=2-5]
	\arrow["{w^{-1}_{15}}"{description}, from=1-6, to=1-5]
	\arrow["{w^{-1}_{19}}"{description}, from=1-7, to=2-7]
	\arrow["{w^{-1}_{20}}"{description}, from=1-8, to=1-7]
	\arrow["{w^{-1}_{24}}"{description}, from=1-9, to=2-9]
	\arrow["{w^{-1}_{25}}"{description}, from=1-10, to=1-9]
	\arrow["{w^{-1}_{3}}"{description}, from=2-1, to=3-2]
	\arrow["{w^{-1}_{6}}"{description}, from=2-2, to=1-2]
	\arrow["{w^{-1}_{8}}"{description}, from=2-3, to=3-3]
	\arrow["{w^{-1}_{11}}"{description}, from=2-4, to=1-4]
	\arrow["{w^{-1}_{13}}"{description}, from=2-5, to=3-4]
	\arrow["{w^{-1}_{16}}"{description}, from=2-6, to=1-6]
	\arrow["{w^{-1}_{18}}"{description}, from=2-7, to=3-7]
	\arrow["{w^{-1}_{21}}"{description}, from=2-8, to=1-8]
	\arrow["{w^{-1}_{23}}"{description}, from=2-9, to=3-8]
	\arrow["{w^{-1}_{26}}"{description}, from=2-10, to=1-10]
	\arrow["{w^{-1}_{2}}"{description}, from=3-2, to=4-3]
	\arrow["{w^{-1}_{7}}"{description}, from=3-3, to=2-2]
	\arrow["{w^{-1}_{12}}"{description}, from=3-4, to=2-4]
	\arrow["{w^{-1}_{17}}"{description}, from=3-7, to=2-6]
	\arrow["{w^{-1}_{22}}"{description}, from=3-8, to=2-8]
	\arrow["{w^{-1}_{27}}"{description}, from=3-9, to=2-10]
	\arrow["{w^{-1}_{1}}"{description}, from=4-3, to=4-4]
	\arrow["{a_1}"{description}, Rightarrow, nfold, from=4-4, to=3-3]
	\arrow["t"{description}, from=4-4, to=4-5]
	\arrow["{a_2}"{description}, Rightarrow, nfold, from=4-5, to=3-4]
	\arrow["z"{description}, from=4-5, to=4-6]
	\arrow[curve={height=12pt}, between={0.2}{0.8}, Rightarrow, nfold, squiggly, from=4-5, to=7-5]
	\arrow["{a_3}"{description}, Rightarrow, nfold, from=4-6, to=3-7]
	\arrow["{t^{-1}}"{description}, from=4-6, to=4-7]
	\arrow["{a_4}"{description}, Rightarrow, nfold, from=4-7, to=3-8]
	\arrow["{w^{-1}_{29}}"{description}, from=4-7, to=4-8]
	\arrow["{w^{-1}_{28}}"{description}, from=4-8, to=3-9]
	\arrow["t", from=7-5, to=7-5, loop, in=55, out=125, distance=10mm]
	\arrow["{w_1}", from=7-5, to=7-5, loop, in=100, out=170, distance=10mm]
	\arrow["{w_{29}}", from=7-5, to=7-5, loop, in=190, out=260, distance=10mm]
	\arrow["\dots", from=7-5, to=7-5, loop, in=145, out=215, distance=10mm]
	\arrow["z", from=7-5, to=7-5, loop, in=235, out=305, distance=10mm]
	\arrow["{a_1}", from=7-5, to=7-5, loop, in=280, out=350, distance=10mm]
	\arrow["\dots", from=7-5, to=7-5, loop, in=325, out=35, distance=10mm]
	\arrow["{a_4}", from=7-5, to=7-5, loop, in=10, out=80, distance=10mm]
\end{tikzcd}\]

\begin{proposition}
The link $\mathrm{Lk}(v,K)$ has no loops, parallel edges or triangles. Therefore, its girth is more than 3.
\end{proposition}

\begin{proof}
No new vertices are introduced in the subdivision $K$. Each diagonal $a_{R,k}$ is therefore a loop at $v$ in $K$. Diagonals belonging to different relations are distinct edges.

For every oriented edge $e$, we write $$ e^{+}:= (e,0), \ \  e^{-} := (e,1) $$ for its initial and terminal germs at $v$. These are distinct vertices of the link at $v$. The germs of the original edges are $$ b^{\pm}, c_{1}^{\pm},\dots,c_{r}^{\pm}, d_{1}^{\pm},\dots,d_{s}^{\pm} $$ and the germs of the diagonal edges are $$ a^{\pm}_{R,1},a^{\pm}_{R,2},a^{\pm}_{R,3},a^{\pm}_{R,4}  $$ for each relation $R$. We call them the old and new germs, respectively. There are $r+rs$ original relations and four diagonal edges for each relation so the link has $$ 2(1+r+s) + 8(r+rs) = 177466 $$ link vertices. There are five octagons for each relation and eight corners in each octagon, giving $$ 40 (r+rs) = 879200 $$ link edges.

Fix a relation $R=tzt^{-1}W^{-1}$ where $W=w_{1}\dots w_{29}$. The five octagon boundary words show that the edges joining old germs are exactly $$w_{k}^{-} - w_{k+1}^{+} $$ for each $k\in \left\{ 1,\dots,28 \right\} \setminus \left\{ 7,12,17,22 \right\}$ as $R$ ranges over the defining relations. Such an edge has endpoints of opposite signs, so it is not a loop. Moreover, its negative endpoint and positive endpoint determine the ordered pair $(w_{k},w_{k+1})$ and no such pair occurs twice among all $C_{1},\dots,C_{r}$-words as well as the $D_{1,1}, \dots, D_{s,r}$-words. The two families use disjoint alphabets. Hence, no two edges joining old germs are parallel. These edges cannot form a triangle either, since their endpoint signs alternate along any path made from them.

The remaining link edges are given in the following table.

\begin{center}
\begin{tabular}{c@{\qquad}c@{\qquad}c}
\toprule
$k$ & neighbors of $a_{R,k}^+$ & neighbors of $a_{R,k}^-$\\
\midrule
1 & $w_1^+,\ t^+$ & $w_7^-,\ w_8^+$\\
2 & $t^-,\ z^+$ & $w_{12}^-,\ w_{13}^+$\\
3 & $z^-,\ t^-$ & $w_{17}^-,\ w_{18}^+$\\
4 & $t^+,\ w_{29}^-$ & $w_{22}^-,\ w_{23}^+$\\
\bottomrule
\end{tabular}
\end{center}

Every corner containing a new germ joins it to an old germ, and each new germ occurs exactly two corners. The two neighbors listed in each entry are distinct, either by sign or letter, across all relations. Thus no edge incident to a new germ is a loop and no two edges incident to the same new germ are parallel. This proves the link has no loops or parallel edges.

It remains to exclude triangles containing a new germ. There is no edge between two new germs, so such a triangle would consist of a new germ and its old neighbours. We show that their neighbours are never joined by a link edge.

\begin{itemize}
\item First consider $a^{+}_{R,1}$ and $a^{+}_{R,3}$. Their two neigbours have the same sign whereas every edge between old germs must have endpoints of opposite signs.
\item For $a^{+}_{R,2}$ and $a^{+}_{R,4}$, Their two neighbours belong to different $c,d$-alphabets whereas every edge between old germs but between letters of the same alphabet.
\item Now consider $a^{-}_{R,k}$. The pairs of neighbours are precisely the ordered pairs separated by diagonal edges and they do not share a corner.
\end{itemize}

The link consequently has no triangles and its girth is at least four.
\end{proof}

\subsection{Convex cocompact embedding}\label{sec:ccembb}

We have constructed a compact octagonal complex $K$ with fundamental group $\pi_{1}(K) \isom G$ and satisfying $\mu(K)\geq 4$. Therefore, its universal cover $X:= \tilde{K}$, also an octagonal complex satisfying $\mu(X)\geq 4$, has a cocompact group of isometries $$ G \isom \pi_{1}(K) \hookrightarrow \mor{Isom}(X) $$
Therefore, by~\ref{BHthm} we have a faithful convex cocompact representation $$ G\isom \pi_{1}(K) \hookrightarrow \mor{Isom}(\RH^{d}) $$for some $d\geq 2$. 

\section{Free subgroups}\label{sec:free}

\subsection{HNN extensions}
We recall the form of Britton's lemma which will be used below.

\begin{definition}
Let $B\leq A$ be groups and $\theta: B\to A$ be any injective group homomorphism. The \textbf{HNN extension} $A*_{\theta}\left\langle t \right\rangle$ of $A$ is the group presented by $$A*_{\theta}\left\langle t \right\rangle:= \left\langle A,t \middle\vert \forall b\in B, tbt^{-1} = \theta(b) \right\rangle  $$
\end{definition}

\begin{lemma}[Britton's lemma {\cite[Lemma 2]{2013baker_cannonthurston}}]\label{lem:brit}
Let a nonempty word $w$ on the letters $(A\setminus \left\{ 1_{A} \right\}) \sqcup \left\{ t,t^{-1} \right\}$ contains no two consecutive letters from $A \setminus \left\{ 1_{A} \right\}$ and no subword of the following form.
\begin{enumerate}
\item $t t^{-1}$
\item $t^{-1}t$
\item $t b t^{-1}$ for $b\in B$
\item $t^{-1}c t$ for $c\in \theta(B)$
\end{enumerate}

Then $w\neq 1_{A*_{\theta}\left\langle t \right\rangle}$.
In particular, the natural map $$ \iota_{A}: A\to A *_{\theta} \left\langle t \right\rangle  $$ is injective and $t$ generates an infinite cyclic group of $A*_{\theta}\left\langle t \right\rangle$ trivially intersecting $\iota_{A}(A)$.
\end{lemma}

Thus, the HNN extension is indeed a group \textit{extension} of $A$.

\subsection{The subgroups}
We now identify the free groups used in the construction.

\begin{lemma}\label{lem:freeone}
The subgroups $$ C:=\left\langle c_{1},\dots,c_{r}\right\rangle_{G},\qquad D:=\left\langle d_{1},\dots,d_{s}\right\rangle_{G} $$ of $G$ are free on the given generators and have trivial intersection. 
\end{lemma} 

\begin{proof} 
We have the tower of HNN extensions 
$$ \begin{aligned} \left\langle d_{1},\dots,d_{s}\right\rangle &\hookrightarrow \left\langle d_{1},\dots,d_{s}\right\rangle*_{\psi_{1}}\left\langle c_{1}\right\rangle \\ &\hookrightarrow \left(\left\langle d_{1},\dots,d_{s}\right\rangle*_{\psi_{1}}\left\langle c_{1}\right\rangle\right)*_{\psi_{2}}\left\langle c_{2}\right\rangle \\ &\hookrightarrow\dots \\ &\hookrightarrow\underbrace{ \left(\left(\left\langle d_{1},\dots,d_{s}\right\rangle*_{\psi_{1}}\left\langle c_{1}\right\rangle\right)*_{\psi_{2}}\left\langle c_{2}\right\rangle\right)\dots*_{\psi_{r}}\left\langle c_{r}\right\rangle }_{ =:Q } \\ &\hookrightarrow \left(\left(\left(\left\langle d_{1},\dots,d_{s}\right\rangle*_{\psi_{1}}\left\langle c_{1}\right\rangle\right)*_{\psi_{2}}\left\langle c_{2}\right\rangle\right)\dots*_{\psi_{r}}\left\langle c_{r}\right\rangle\right)*_{\phi}\left\langle b\right\rangle \\ &\isom G. \end{aligned} $$ 
By~\ref{lem:brit}, every map in the above tower is injective. Therefore, we have the embedding $$ Q \hookrightarrow G $$ whose image is $\left\langle d_{1},\dots,d_{s},c_{1},\dots,c_{r} \right\rangle_{G}$.

Also, the natural map $$j: \left\langle d_{1},\dots,d_{s}\right\rangle\hookrightarrow G $$ is injective, and hence $D$ is free on $d_{1},\dots,d_{s}$. 

Now consider the homomorphism $$ \begin{aligned} p:Q&\longrightarrow\left\langle c_{1},\dots,c_{r}\right\rangle \\ d_{j}&\longmapsto 1, \\ c_{k}&\longmapsto c_{k}. \end{aligned} $$ This homomorphism is well-defined, since every relation $$ c_{k}d_{j}c_{k}^{-1}=D_{j,k} $$ is mapped to the trivial relation $1=1$. Thus, the composition $$ \left\langle c_{1},\dots,c_{r}\right\rangle\xrightarrow{j}Q\xrightarrow{p}\left\langle c_{1},\dots,c_{r}\right\rangle $$ is the identity. Therefore, $j$ is injective.

Since $Q\hookrightarrow G$, and the image of $\left\langle c_{1},\dots,c_{r} \right\rangle \xhookrightarrow{j} Q \hookrightarrow G$ is $C$, we conclude that $C$ is free on the generators $c_{1},\dots,c_{r}$.

Finally, let $g\in C\cap D$. Since $g\in D$, we have $p(g)=1$, while since $g\in C$, we have $p(g)=g$. Therefore, $g=1_{G}$, and hence $$ C\cap D=\left\{1_{G}\right\}. $$
\end{proof}

Therefore, we have the following diagram of groups.

\[\begin{tikzcd}
	& C & \\
	D & Q & {Q *_\phi \langle b \rangle \cong G}
	\arrow["\phi"{description}, hook, from=1-2, to=1-2, loop, in=55, out=125, distance=10mm]
	\arrow[hook, from=1-2, to=2-2]
	\arrow[hook, from=2-1, to=2-2]
	\arrow[hook, from=2-2, to=2-3]
\end{tikzcd}\]

\begin{restatable}[]{lemma}{free}\label{thm:free}
The subgroup $$ H:= \left\langle b,d_{1},\dots,d_{s} \right\rangle_{G}  $$ is free on the given generators.
\end{restatable}

\begin{proof}
Consider the natural homomorphism $D*\left\langle b \right\rangle\to G$, that is, we have the following diagram.

\[\begin{tikzcd}
	& C & \\
	D & Q & {Q *_\phi \langle b \rangle \cong G} \\
	& {D * \langle b \rangle}
	\arrow["\phi"{description}, hook, from=1-2, to=1-2, loop, in=55, out=125, distance=10mm]
	\arrow[hook, from=1-2, to=2-2]
	\arrow[hook, from=2-1, to=2-2]
	\arrow[hook, from=2-1, to=3-2]
	\arrow[hook, from=2-2, to=2-3]
	\arrow[from=3-2, to=2-3]
\end{tikzcd}\]

Consider a nonempty reduced word $w\in D * \left\langle b \right\rangle$. If $w\in D$ then $w\neq 1_{G}$ because the map $D \hookrightarrow G$ is injective. Otherwise, we may write $w$ in one of the following forms. $$ w = \begin{cases} b^{n_{0}} h_{1}  b^{n_{1}} h_{2}\dots h_{k} b^{n_{k}}\\ h_{0} b^{n_{0}} h_{1}  b^{n_{1}} h_{2}\dots h_{k} b^{n_{k}}\\b^{n_{0}} h_{1}  b^{n_{1}} h_{2}\dots h_{k} b^{n_{k}} h_{k+1}\\ h_{0} b^{n_{0}} h_{1}  b^{n_{1}} h_{2}\dots h_{k} b^{n_{k}} h_{k+1} \end{cases} $$
Here, each $h_{j}\in D \setminus \left\{ 1_{G} \right\}$ and each $n_{j}\in \Z \setminus \left\{ 0 \right\}$. Because each $h_{j}$ lies in $D \setminus \left\{ 1_{G} \right\}$ while $D\cap C = \left\{ 1_{G} \right\}$ and $\phi(C) \subseteq C$. Thus, $$ h_{j} \in D \setminus \left\{ 1_{G} \right\}  \subseteq  G \setminus (C \cup \phi(C)) $$
Therefore, by applying~\ref{lem:brit} on $Q \hookrightarrow Q *_{\phi} \left\langle b \right\rangle\isom G$, we have $w \neq 1_{G}$, and the natural homomorphism $D * \left\langle b \right\rangle\to G$ is injective.
\end{proof}

\begin{lemma}\label{lem:intersection}
For the subgroups $$ H:=\left\langle b,d_{1},\dots,d_{s}\right\rangle_{G},\qquad C:=\left\langle c_{1},\dots,c_{r}\right\rangle_{G}, $$ we have $H\cap C=\left\{1_{G}\right\}$. 
\end{lemma}

\begin{proof} 
Let $h\in H\cap C$. Suppose first that $h$ contains the letter $b$. Since $H$ is free on $b,d_{1},\dots,d_{s}$, we can write $h$ in one of the following forms. $$ h= \begin{cases} b^{n_{1}}d_{1}b^{n_{2}}\dots b^{n_{k}}\\ d_{0}b^{n_{1}}d_{1}b^{n_{2}}\dots b^{n_{k}}\\ b^{n_{1}}d_{1}b^{n_{2}}\dots b^{n_{k}}d_{k} \\ d_{0}b^{n_{1}}d_{1}b^{n_{2}}\dots b^{n_{k}}d_{k} \end{cases} $$ Here, $k\geq 1$, every $n_{i}\in \Z \setminus \left\{ 0 \right\}$ and for $1< i < k$ we have $d_{i} \in D\setminus\left\{1_{G}\right\}$. As $h\in C$, there exists $c\in C$ such that $h=c$ in $G$. Therefore, $$ d_{0}b^{n_{1}}d_{1}b^{n_{2}}\dots b^{n_{k}}d_{k}c^{-1}=1_{G}. $$ However, $$ D\cap C=\left\{1_{G}\right\} $$ and, as $\phi(C)\subseteq C$, we also have $$ D\cap\phi(C)=\left\{1_{G}\right\} $$ as well. Therefore, after combining the two final letters $d_{k}$ and $c^{-1}$ when necessary, the above word satisfies all the assumptions of~\ref{lem:brit}. Hence, it is not equal to $1_{G}$, which is a contradiction. Thus, $h$ does not contain the letter $b$, and hence $h\in D$. Since $h\in C$ and $$ D\cap C=\left\{1_{G}\right\}, $$ we conclude that $h=1_{G}$. Therefore, $H\cap C=\left\{1_{G}\right\}$.
\end{proof}

\begin{lemma}
The group $G$ is torsion-free.
\end{lemma}

\begin{proof}
We first show that if $A$ is torsion-free and
$$
A*_{\theta}\left\langle t\right\rangle
$$
is an HNN extension where $\theta: B \to A$ is injective, then this HNN extension is also torsion-free.

Let $g\in A*_{\theta}\left\langle t\right\rangle$ be an element of
finite order. By conjugating $g$ and repeatedly applying the defining
relations, we may assume either that $g\in A$, or that $g$ is
represented by a word
$$
w=a_{0}t^{\epsilon_{1}}a_{1}\dots
t^{\epsilon_{m}}a_{m},
$$
with $m\geq 1$, such that no forbidden subword from~\ref{lem:brit} occurs, including between the end and the beginning of
the word. Indeed, if such a subword occurs between the end and the
beginning, we cyclically permute the word and apply the corresponding
defining relation. This produces a conjugate of $g$ containing fewer
letters $t^{\pm1}$. Repeating this process gives the required word.

Now, for every $n\geq 1$, the word
$$
w^{n}
$$
contains no forbidden subword from~\ref{lem:brit}. Therefore,
$$
w^{n}\neq 1
$$
for every $n\geq 1$. This contradicts the assumption that $g$ has
finite order. Hence $g$ is conjugate to an element of $A$. Since $A$
is torsion-free, we conclude that $g=1$. Thus every HNN extension of a
torsion-free group by an injective homomorphism is torsion-free.

The group
$$
\left\langle d_{1},\dots,d_{s}\right\rangle
$$
is free and therefore torsion-free. We obtain $Q$ by successively
adjoining the elements $c_{1},\dots,c_{r}$ using the injective
homomorphisms $\psi_{1},\dots,\psi_{r}$. Therefore, $Q$ is
torsion-free.

Finally,
$$
G\isom Q*_{\phi}\left\langle b\right\rangle,
$$
where $\phi$ is injective. Therefore, $G$ is torsion-free.
\end{proof}

\begin{corollary}
The faithful convex cocompact representation constructed in~\ref{sec:ccembb} has image of purely hyperbolic-type.
\end{corollary}

\begin{proof}
Let $\rho:G \hookrightarrow \mor{Isom}(\RH^{d})$ be that representation. Since the image $\rho(G)$ is convex cocompact it contains no parabolic-type element. Suppose $\rho(g)\in \rho(G)$ is of elliptic-type. Then $\rho(g)$ has finite order. However, the representation is faithful and $G$ is torsion-free, so $g=1_{G}$. Hence, every nonidentity element of $\rho(G)$ is of hyperbolic-type.
\end{proof}

\begin{lemma}
The elements $b,c_{1}\in G$ do not commute.
\end{lemma}

\begin{proof}
The relation associated to $c_{1}$ is $$ bc_{1}b^{-1}=C_{1}. $$ If $b$ and $c_{1}$ commute, then $C_{1}=c_{1}$ in $G$. However, $C$ is free on $c_{1},\dots,c_{r}$ and embeds in $G$, while $C_{1}$ is a positive word of length $29$. Hence, $C_{1}\neq c_{1}$ in $C$ and therefore also in $G$, which is a contradiction. Thus, $b$ and $c_{1}$ do not commute.
\end{proof}

\subsection{Boundary obstruction}\label{sub:bd}

Now we prove the following.

\begin{lemma}\label{lem:boundary}
Let $$ \rho:G \to \mor{Isom}(\RH^{d}) $$be a discrete faithful representation such that $\rho(G)$ is of purely hyperbolic-type. Then for the free subgroup $H<G$ and some $o\in \RH^{d}$, the orbit map $$\begin{aligned} H \isom \rho(H)& \to \R \pmb{H}^{d}  \\ h&\mapsto \rho(h)o \end{aligned}$$ has no Cannon-Thurston extension.
\end{lemma}

We will prove this by constructing two sequences $\left\{ x_{n} \right\}, \left\{ y_{n} \right\}$ in $H$ which converge to the same point in $\partial H$ but $\left\{ \rho(x_{n}) o\right\}$ and $\left\{ \rho(y_{n})o \right\}$ converge to a different point of $\partial\RH^{d}$ for some $o\in \RH^{d}$.

Consider the conjugate of $c_{1}$ by $b^{m}$. $$ \begin{aligned} u_{m} &:= b^{m} c_{1}b^{-m} &\in G \\ &= { \phi^{m}(c_{1}) } \\ &= \phi^{m-1}(C_{1}) \\ &= c_{j_{1}}\dots c_{j_{l^{m}}} & \in C   \end{aligned} $$
Also consider the conjugate of $d_{1}$ by $u_{m}$.  $$\begin{aligned}  w_{m} &:= u_{m} d_{1}u_{m}^{-1} & \in G  \\ & = c_{j_{1}} \dots \underbrace{ c_{j_{l^{m}}} d_{1} c_{j_{l^{m}}}^{-1} }_{ D_{\alpha_{1},\beta_{1}} } \dots c_{j_{1}}^{-1} \\ &= c_{j_{1}}\dots c_{j_{l^{m}-1}} d_{\gamma_{1}}\dots d_{\gamma_{l} } c_{j_{l^{m}-1}}^{-1} \dots c_{j_{1}}^{-1} \\ & \ \ \  \dots\\ &= d_{\gamma^{l^{m}}_{1}} \dots d_{\gamma_{l^{l^{m}}}^{l^{m}}} & \in D  \end{aligned}$$
Therefore, $w_{m}$ is a positive word in $D$. We prove this formally in the following proposition.

\begin{proposition}\label{prop:pos}
For every $m\geq 0$ consider the elements $u_{m}:= \phi^{m}(c_{1})$ and $w_{m}:= u_{m}d_{1}u_{m}^{-1}$ in $G$. The element $u_{m}$ is represented by a positive word in $\left\langle c_{1},\dots,c_{r} \right\rangle$ of length $l^{m}$ and the element $w_{m}$ is represented by a positive word of length $l^{l^{m}}$ in $\left\langle d_{1},\dots,d_{s} \right\rangle$.
\end{proposition}

\begin{proof}
We first prove the assertion about $u_{m}$ by induction on $m$.

\begin{itemize}
\item \textbf{Base case:} For $m=0$, we have $u_{0}=c_{1}$ which is a positive word of length $1=l^{0}$.
\item \textbf{Induction hypothesis:} We assume $u_{m}= \phi^{m}(c_{1})$ is a positive word of length $l^{m}$ in the alphabet $\left\{ c_{1},\dots,c_{r} \right\}$.
\item \textbf{Inductive step:} Since $\phi$ maps each of the generators $c_{1},\dots,c_{r}$ to a postive word of length $l$, the word $u_{m+1}=\phi(u_{m})$ is positive and has length $l \cdot l^{m} = l^{m+1}$.
\end{itemize}

By induction, the assertion holds for every $m\geq 0$. Fix $m$ and write $$ u_{m} = c_{j_{1}} \dots c_{j_{l^{m}}}$$ We now prove by induction on $k$ that conjugating $d_{1}$ by the last $k$ letters of $u_{m}$ produces a positive word in the alphabet $\left\{ d_{1},\dots,d_s \right\}$ of length $l^{k}$.

\begin{itemize}
\item \textbf{Base case:} For $k=0$, no conjugation is performed and the word is $d_{1}$ which has length $1=l^{0}$.
\item \textbf{Induction hypothesis:} We assume that conjugation by the last $k$ letters of $u_{m} = c_{j_{1}} \dots c_{j_{l^{m}}}$ produces a positive word in the alphabet $\left\{ d_{1},\dots,d_s \right\}$ of length $l^{k}$, that is, $$( c_{j_{l^{m}-k-1}} \dots c_{j_{l^{m}}})u_{m} (c_{j_{l^{m}-k-1}} \dots c_{j_{l^{m}}} )^{-1} = d_{\gamma_{1}^{k} }\dots d_{\gamma^{k}_{l^{k}}} $$
\item \textbf{Inductive step:} We conjugate by $c_{j_{l^{m}-k}}$ and obtain $$ c_{j_{l^{m}-k}}  (d_{\gamma_{1}^{k} }\dots d_{\gamma^{k}_{l^{k}}} )  c_{j_{l^{m}-k}}^{-1} = \psi_{j_{l^{m}-k}}( d_{\gamma_{1}^{k} }\dots d_{\gamma^{k}_{l^{k}}} )$$ This homomorphism replaces every generator $d_{j}$ by a positive word of length $l$. Hence, the resulting word is positive and has length $l^{k+1}$.
\end{itemize}

After all the $l^{m}$ conjugations, we obtain $w_{m}$ as a positive word in $\left\{ d_{1},\dots,d_{s} \right\}$ of length $l^{l^{m}}$.

\end{proof}

For $m\geq 1$ set $$\begin{aligned}  x_{m}&:= b^{-m}  \\ y_{m} &:= b^{-m} w_{2m} \end{aligned}$$
By proposition~\ref{prop:pos}, $w_{2m}$ is a nonempty positive word in $D$, so $x_{m},y_{m}\in H= \left\langle b,D \right\rangle_{G}$. We also have $$ \begin{aligned} y_{m} &:= b^{-m} w_{2m}  \\ &= b^{m} c_{1} b^{-2m} d_{1} b^{2m} c_{1}^{-1} b^{-2m} & \in G \\ &= b^{-m} d_{\gamma^{l^{2m}}_{1}} \dots d_{\gamma_{l^{l^{2m}}}^{l^{2m}}} & \in H \end{aligned} $$
\begin{proposition}
In $H \cup \partial_{\infty}H$ we have $$ x_{n} \xrightarrow{ n\to \infty} b^{-\infty} \text{ and } y_{n} \xrightarrow{ n\to \infty} b^{-\infty}$$
\end{proposition}

\begin{proof}
The first $n$ letters of $x_{n},y_{n}$ in the generators $\left\{ b,d_{1},\dots,d_{s} \right\}$ is $b^{-n}$. As $H\isom F_{g}$, we conclude both sequence converge to $b^{-\infty}\in \partial F_{g}$.
\end{proof}

Now we wish to show $\left\{ \rho(x_{n}) o\right\}$ and $\left\{ \rho(y_{n})o \right\}$ converge to a different point of $\partial\RH^{d}$ for some $o\in \RH^{d}$. For this we need the two lemmas that follow.

\begin{lemma}[Common fixed point of hyperbolic-type isometries]\label{lem:com}
Let $\Lambda<\mor{Isom}(\RH^{d})$ be a subgroup of purely hyperbolic-type. If two elements $\Lambda$ have a common fixed point in $\partial\RH^{d}$, then they commute.
\end{lemma}

\begin{proof}
Conjugating we may assume the common fixed point to be $\infty$ in the upper-half space model of $\RH^{d}$. Then the two isometries are of the form $$ \gamma_{i}(x) = \lambda_{i} O_{i}(x)+ a_{i} $$ where $\lambda_{i}>0, O_{i}\in \nit{O}(d-1)(\R), a_{i}\in \R^{d-1}$ for $i\in\left\{ 1,2 \right\}$. Then $$ \gamma_{1}\gamma_{2}\gamma_{1}^{-1}\gamma_{2}^{-1} = O(x) + b $$ for some $O\in \nit{O}(d-1)(\R),b\in \R^{d-1}$. That is, the commutator has similarity ratio 1. Then it is not an isometry of hyperbolic-type. As $\Lambda$ is of purely hyperbolic-type, $\gamma_{1}\gamma_{2}\gamma_{1}^{-1}\gamma_{2}^{-1}=\mathsf{Id}$ and therefore the two isometries commute.
\end{proof}

\begin{lemma}[Convergence with moving inputs]\label{lem:moving}
Let $B\in \mor{Isom}(\RH^{d})$ be of hyperbolic-type with attracting fixed point $B^{+\infty}$ and repelling $B^{-\infty}$. If $z_{n} \xrightarrow{ n\to \infty}z\neq B^{-\infty}$ is a sequence in $\RH^{d} \cup \partial \RH^{d}$ and $k_{n}\to \infty$ then $$\begin{aligned}  B^{k_{n}}(z_{n}) \xrightarrow{n\to \infty} B^{+\infty}   \end{aligned}$$ If $y_{n} \xrightarrow{ n\to \infty}y\neq B^{+\infty}$ then $$ B^{-k_{n}}(y_{n}) \xrightarrow{n\to \infty} B^{-\infty} $$
\end{lemma}

\begin{proof}
As $B^{k_{n}}$ converges uniformly on compact subsets of $(\RH^{d} \cup \partial \RH^{d}) \setminus \left\{ B^{-\infty} \right\}$ to the constant map $B^{+\infty}$, we choose a compact neighbourhood of $z$ in $(\RH^{d} \cup \partial \RH^{d}) \setminus \left\{ B^{-\infty} \right\}$ and conclude $\begin{aligned}  B^{k_{n}}(z_{n}) \xrightarrow{n\to \infty} B^{+\infty}   \end{aligned}$. Now we apply this assertion to $B^{-1}$ and conclude the second.
\end{proof}

\begin{proposition}
We have $$ \lim_{ n \to \infty }  \rho(x_{n})o \neq \lim_{ n \to \infty }  \rho(y_{n})o $$ for some $o\in \R \pmb{H}^{d}$
\end{proposition}

\begin{proof}
Consider $$ \begin{aligned} B&:=\rho(b) \\ T&:= \rho(c_{1})\\ A&:= \rho(d_{1}) \end{aligned} $$
All of these are isometries of $\R \pmb{H}^{d}$ hyperbolic-type, then denote their attractive/repelling fixed points in $\partial\R \pmb{H}^{d}$ as $B^{\pm\infty}, T^{\pm \infty}, A^{\pm \infty}$. We have $$ TB^{\pm\infty} \neq B^{\pm\infty} ,  A B^{+\infty} \neq B^{+\infty} $$as $T,B$ and $A,B$ do not commute. Choose $o\in \RH^{d}$ away from all these fixed points and their iterates. The first sequence converges $$ \rho(x_{n}) o = B^{-n} o \xrightarrow{n\to \infty} B^{-\infty} $$For the second sequence, we have $$ \rho(y_{n}) = B^{n} T B^{-2n} AB^{2n} T^{-1} B^{-2n} $$We evaluate the action of this product on $o$ from right to left  $$ \begin{aligned}  B^{-2n}o &\xrightarrow{n\to \infty} B^{-\infty} \\ T^{-1} B^{-2n} o &\xrightarrow{n\to \infty} T^{-1} B^{-\infty} \\ B^{2n} T^{-1} B^{-2n} o &\xrightarrow{n\to \infty}  B^{+\infty} \\ AB^{2n} T^{-1} B^{-2n} o &\xrightarrow{n\to \infty} A(B^{+\infty}) \\ B^{-2n} A B^{2n} T^{-1} B^{-2n} o &\xrightarrow{n\to \infty} B^{-\infty}\\ T B^{-2n} A B^{2n} T^{-1} B^{-2n} o &\xrightarrow{n\to \infty} T(B^{-\infty}) \\ \rho(y_{n})o= B^{n} T  B^{-2n} A B^{2n} T^{-1} B^{-2n} o &\xrightarrow{n\to \infty} B^{+\infty} \end{aligned} $$
with repeated application of~\ref{lem:moving}. Therefore, $$ \begin{aligned} \rho(x_{n}) o &\xrightarrow{n\to \infty} B^{-\infty} \\ \rho(y_{n}) o &\xrightarrow{n\to \infty} B^{+\infty}\end{aligned} $$
and since $B^{-\infty}\neq B^{+\infty}$, the two sequences have different limits.
\end{proof}

\begin{proof}[Proof of~\ref{lem:boundary}]
Suppose the orbit map admitted a continuous Cannon-Thurston extension $$ \hat{\iota}: H \cup \partial H \to \RH^{d} \cup \partial\RH^{d} $$ The two sequences converge to the same point $b^{-\infty}\in \partial H$. By continuity, both image sequences $\rho(x_{m}), \rho(y_{m})$ would have to converge to the same point $\hat{\iota}(b^{-\infty})$. The preceding proposition shows instead the limits are distinct. This contradiction proves the lemma.

\end{proof}

\subsection{Proper conjugation}\label{sub:propconj}
We first prove the proper inclusion algebraically and then pass to the faithful representation.

\begin{lemma}\label{lem:propconj}
Let $C<G$ be the free subgroup generated by $c_{1},\dots,c_{r}$. Then for the element $b\in G$, $bCb^{-1}$ is a proper subgroup of $C$.
\end{lemma}

\begin{proof}
Consider the homomorphism $$ \begin{aligned} \ell : C &\to \Z \\ c_{k} &\mapsto 1 \end{aligned} $$
Each $\phi(c_{k})$ has length 29, therefore $\ell(\phi(C)) \subseteq 29\Z$. However, $\ell(C)= \Z$. Therefore, $\phi(C)= bCb^{-1}$ is a proper subgroup of $C$.
\end{proof}

\begin{lemma}\label{lem:proper}
Let $$ \rho:G \to \mor{Isom}(\RH^{d}) $$ be a discrete faithful representation such that $\rho(G)$ is of purely hyperbolic-type. Then for the free subgroup $C:= \left\langle c_{1},\dots,c_{r} \right\rangle_{G}$, the group $\rho(C)$ is nonelementary and for the element $b\in G$, the conjugate $\rho(b)\rho(C)\rho(b)^{-1}$ is a proper subgroup of $\rho(C)$.
\end{lemma}

\begin{proof}

An elementary discrete group at most 2 elements in the limit set. The fixed points of hyperbolic-type elements in the group are in the limit set. Then if $a,b$ are noncommuting elements of the discrete group, then by lemma~\ref{lem:com} we have 4 distinct fixed points of $a$ and $b$. Therefore there are at least 4 points in the limit set and thus the group generated by $a$ and $b$ is nonelementary. By~\ref{lem:intersection}, $b$ and $c_{1}$ do not commute. Therefore, $\rho(b)$ and $\rho(c_{1})$ do not commute. Hence, $\rho(C)$ is nonelementary.

By~\ref{lem:propconj} we conclude that the conjugate $\rho(b)\rho(C)\rho(b)^{-1}$ is a proper subgroup of $\rho(C)$.
\end{proof}

\section{Result and further developments}

By identifying $G$ with the image of the discrete and faithful representation $\rho$ constructed in~\ref{sec:ccembb} together with the results of~\ref{sec:free} we obtain the main theorem.

\repeatboxed{\mainresult}

Therefore, as proposed, this answers free counterpart of~\ref{q:wct} and~\ref{q:kpc} both in the negative.

The homomorphism $$ \begin{aligned}  \iota_{+} :  \mor{Isom}(\RH^{d}) \isom O^{+}(1,d)(\R) &\hookrightarrow \mor{Isom}^{+}(\RH^{d+1})  \isom SO^{+}(1,d+1)(\R) \\ A & \mapsto \begin{bmatrix} A\\ &\det A \end{bmatrix}  \end{aligned} $$ preserves the standard totally geodesic subspace $\iota:\RH^{d}\hookrightarrow \RH^{d+1}$. Set $$ \rho_{2}:= \iota_{+}\circ \rho: G \hookrightarrow \mor{Isom}^{+}(\RH^{d+1})$$ Then $\rho_{2}$ is an orientation-preserving purely hyperbolic convex cocompact embedding of $G$ with free subgroups $H,C$ all the preceding properties.

Therefore, it also answers~\ref{q:ppc} in the negative.

\subsection{Convergence of the Poincare series} We recall the definitions of Poincare series and critical exponent of discrete subgroups.

\begin{definition}[Poincare series and critical exponent]
The Poincare series of dimension $\alpha\geq 0$ of a discrete subgroup $\Gamma<\mor{Isom}(\RH^{d})$ is the sum $$ \sum_{\gamma\in \Gamma} \exp(-\alpha d(o,\gamma o)), \ \alpha \geq 0$$ for some $o\in \RH^{d}$. The critical exponent $\delta(\Gamma)$ is the infimum of all $s$ where the Poincare series converges. If the series diverges at $s=\delta(\Gamma)$, we say $\Gamma$ is of \textbf{divergence type}. Otherwise it is of \textbf{convergence type}.
\end{definition}

The critical exponent $\delta(\Gamma)$ lies in $[0,d-1]$. Discrete subgroups of finite covolume diverge at $\delta(\Gamma)=d-1$. More generally, geometrically finite groups are also of divergence type. See~\cite{1989nicholls_ergodic} for an introduction.

For groups of divergence type, one considers the Patterson-Sullivan measures by taking weak limits on the compactification $\RH^{d} \cup \partial \RH^{d}$ of subsequences of a normalized sum of Dirac measures on the orbit similar to the Poincare series $$\frac{1}{\sum_{\gamma\in \Gamma} \exp(-\alpha d(o,\gamma o))} \sum_{\gamma\in \Gamma} \delta_{\gamma o} \exp(- \alpha d(o,\gamma o))$$ as $\alpha\downarrow \delta(\Gamma)$. Such limiting measures are $\Gamma$-conformal densities supported on the limit set $\Lambda(\Gamma):= \overline{\Gamma \left\{ o \right\}}\cap \partial\RH^{d}$ and for divergent type groups they are unique. Using these conformal densities and their uniqueness,~\cite{2009matsuzaki_pattersonsullivan} proved the following theorem.

\begin{theorem}[{\cite[Theorem 1.1]{2009matsuzaki_pattersonsullivan}}]
A discrete subgroup of $\mor{Isom}^{+}(\RH^{d})$ of divergence type cannot have proper conjugation.
\end{theorem}

The discrete subgroup $\rho_{2}(C) \subseteq \mor{Isom}^{+}(\RH^{d+1})$ is nonelementary and $\rho_{2}(b) \rho_{2}(C) \rho_{2}(b)^{-1}$ is a proper subgroup of $\rho_{2}(C)$ where $\rho_{2}(b)\in \mor{Isom}^{+}(\RH^{d+1})$. Therefore, by the above theorem, we conclude $\rho_{2}(C)$ is of convergence type.

As the embedding $\iota: \RH^{d} \hookrightarrow\RH^{d+1}$ is isometric,we have $$ d_{\RH^{d+1}} (\iota(o),\rho_{2}(c)\iota(o)) = d_{\RH^{d}}(o,\rho(c)o)$$ for $o\in \RH^{d}$. Therefore, for every $\alpha \geq0$ we have $$ \sum_{g\in \rho_{2}(C)} \exp(-\alpha  d_{\RH^{d+1}}(\iota(o),g \iota(o))) = \sum_{h\in \rho (C)} \exp(-\alpha d_{\RH^{d}}(o,ho)) $$ Thus, $\rho_{2}(C)$ and $\rho(C)$ have the same critical exponent and their Poincare series have the same behaviour at that exponent. Hence, $\rho(C)$ is also of convergence type.

As recalled above, every nonelementary geometrically finite group is of divergence type, we conclude $\rho(C)$ is geometrically infinite.

The subgroup $\rho(H)$ is geometrically infinite as well, as it is of purely hyperbolic type without a Cannon-Thurston map.

\begin{corollary}
The free subgroups $\rho(H)$ and $\rho(C)$ are nonelementary and geometrically infinite.
\end{corollary}

\subsection{Optimality and further questions}

The group $H$ constructed above has rank $785$ and the group $C$ has rank $28$. The group $G$ embeds in $\mor{Isom}(\RH^{d})$ for some $d\geq 2$. We do not know the optimal values of $d$ and the ranks of $H,C$ for which the above construction works.

\begin{question}
For each of these following conditions, what is the smallest $d\geq 4$ for which there exists a discrete faithful representation
$$
\rho\colon F_g\longrightarrow \mor{Isom}(\RH^d)
$$
with image $\Gamma=\rho(F_g)$ of purely hyperbolic-type satisfying that condition? What is the smallest $g$ for which that is true?
\begin{enumerate}
    \item The orbit map of $\rho$ admits no Cannon-Thurston extension.
    \item There exists $b\in\mor{Isom}(\RH^d)$ such that
    $b\Gamma b^{-1}\subsetneq\Gamma$.
    \item Both preceding conditions hold for the same representation.
\end{enumerate}
\end{question}

Not all discrete, finitely generated, free, purely hyperbolic subgroups of $\mor{Isom}(\RH^{d})$ are subgroups of convex cocompact groups. The following question therefore remains open.

\begin{question}
For each of the following conditions, does there exist a discrete faithful representation
$$
\rho\colon F_g\longrightarrow \mor{Isom}(\RH^d)
$$
for some $g\geq 2, d\geq 4$ with image $\Gamma=\rho(F_g)$ not contained in any convex cocompact subgroup but of purely hyperbolic-type and satisfying that condition?
\begin{enumerate}
    \item The orbit map of $\rho$ admits no Cannon-Thurston extension.
    \item There exists $b\in\mor{Isom}(\RH^d)$ such that
    $b\Gamma b^{-1}\subsetneq\Gamma$.
    \item Both preceding conditions hold for the same representation.
\end{enumerate}
\end{question}

\subsection{Are these free geometrically infinite groups purely high dimensional?}

In his survey,~\cite{2007kapovich_kleinian} explains how all (previously) known examples of finitely generated geometrically infinite subgroups of $\mor{Isom}(\RH^{d})$ can be traced back to constructions related to Kleinian groups. To make this precise, he posed the following problem.

\begin{question}[{\cite[Problem 2.10]{2007kapovich_kleinian}}]
Construct examples of finitely generated geometrically infinite discrete subgroups of $\mor{Isom}(\RH^{d}),d\geq 4$ which do not admit a decomposition as the graph of groups $$ (\mathcal{G}, \Gamma_{v}, \Gamma_{e}) $$ where one of the vertex groups $\Gamma_{v}$ is a quasiconformal deformation of a geometrically infinite discrete subgroup of $\mor{Isom}(\RH^{3})$.
\end{question}

The finitely generated free groups $H,C$ are geometrically infinite from the conclusions of the previous sections. However, it is not clear whether they can be decomposed as the graph of groups as described above. Nonetheless, the constructions above are a new source of examples of geometrically infinite groups in higher dimensions and conclusions we derive from them provide \textit{evidence} that they are genuinely ``high dimensional constructions''.

\printbibliography

\end{document}